\documentclass[reqno,12pt,a4paper]{amsart}

\usepackage{mathrsfs}
\usepackage{amssymb}
\usepackage{amsfonts}
\usepackage{latexsym}
\usepackage{amsthm}
\usepackage{xcolor}
\usepackage{graphicx}
\def\lb{\label}

\newcommand{\er}[1]{\textrm{(\ref{#1})}}

\begin{document}


\renewcommand{\theequation}{\arabic{section}.\arabic{equation}}
\theoremstyle{plain}
\newtheorem{theorem}{\bf Theorem}[section]
\newtheorem{lemma}[theorem]{\bf Lemma}
\newtheorem{corollary}[theorem]{\bf Corollary}
\newtheorem{proposition}[theorem]{\bf Proposition}
\newtheorem{definition}[theorem]{\bf Definition}

\def\a{\alpha}  \def\cA{{\mathcal A}}     \def\bA{{\bf A}}  \def\mA{{\mathscr A}}
\def\b{\beta}   \def\cB{{\mathcal B}}     \def\bB{{\bf B}}  \def\mB{{\mathscr B}}
\def\g{\gamma}  \def\cC{{\mathcal C}}     \def\bC{{\bf C}}  \def\mC{{\mathscr C}}
\def\G{\Gamma}  \def\cD{{\mathcal D}}     \def\bD{{\bf D}}  \def\mD{{\mathscr D}}
\def\d{\delta}  \def\cE{{\mathcal E}}     \def\bE{{\bf E}}  \def\mE{{\mathscr E}}
\def\D{\Delta}  \def\cF{{\mathcal F}}     \def\bF{{\bf F}}  \def\mF{{\mathscr F}}
\def\c{\chi}    \def\cG{{\mathcal G}}     \def\bG{{\bf G}}  \def\mG{{\mathscr G}}
\def\z{\zeta}   \def\cH{{\mathcal H}}     \def\bH{{\bf H}}  \def\mH{{\mathscr H}}
\def\e{\eta}    \def\cI{{\mathcal I}}     \def\bI{{\bf I}}  \def\mI{{\mathscr I}}
\def\p{\psi}    \def\cJ{{\mathcal J}}     \def\bJ{{\bf J}}  \def\mJ{{\mathscr J}}
\def\vT{\Theta} \def\cK{{\mathcal K}}     \def\bK{{\bf K}}  \def\mK{{\mathscr K}}
\def\k{\kappa}  \def\cL{{\mathcal L}}     \def\bL{{\bf L}}  \def\mL{{\mathscr L}}
\def\l{\lambda} \def\cM{{\mathcal M}}     \def\bM{{\bf M}}  \def\mM{{\mathscr M}}
\def\L{\Lambda} \def\cN{{\mathcal N}}     \def\bN{{\bf N}}  \def\mN{{\mathscr N}}
\def\m{\mu}     \def\cO{{\mathcal O}}     \def\bO{{\bf O}}  \def\mO{{\mathscr O}}
\def\n{\nu}     \def\cP{{\mathcal P}}     \def\bP{{\bf P}}  \def\mP{{\mathscr P}}
\def\r{\rho}    \def\cQ{{\mathcal Q}}     \def\bQ{{\bf Q}}  \def\mQ{{\mathscr Q}}
\def\s{\sigma}  \def\cR{{\mathcal R}}     \def\bR{{\bf R}}  \def\mR{{\mathscr R}}
\def\vs{\varsigma}  \def\cS{{\mathcal S}}     \def\bS{{\bf S}}  \def\mS{{\mathscr S}}
\def\t{\tau}    \def\cT{{\mathcal T}}     \def\bT{{\bf T}}  \def\mT{{\mathscr T}}
\def\f{\phi}    \def\cU{{\mathcal U}}     \def\bU{{\bf U}}  \def\mU{{\mathscr U}}
\def\F{\Phi}    \def\cV{{\mathcal V}}     \def\bV{{\bf V}}  \def\mV{{\mathscr V}}
\def\P{\Psi}    \def\cW{{\mathcal W}}     \def\bW{{\bf W}}  \def\mW{{\mathscr W}}
\def\o{\omega}  \def\cX{{\mathcal X}}     \def\bX{{\bf X}}  \def\mX{{\mathscr X}}
\def\x{\xi}     \def\cY{{\mathcal Y}}     \def\bY{{\bf Y}}  \def\mY{{\mathscr Y}}
\def\X{\Xi}     \def\cZ{{\mathcal Z}}     \def\bZ{{\bf Z}}  \def\mZ{{\mathscr Z}}
\def\O{\Omega}


\def\mb{{\mathscr b}}
\def\mh{{\mathscr h}}
\def\me{{\mathscr e}}
\def\mk{{\mathscr k}}
\def\mz{{\mathscr z}}
\def\mx{{\mathscr x}}

\def\be{{\bf e}} \def\bc{{\bf c}} \def\bt{{\bf t}}
\def\bx{{\bf x}} \def\by{{\bf y}}
\def\bv{{\bf v}} 
\def\Om{\Omega} \def\bp{{\bf p}}

\newcommand{\gA}{\mathfrak{A}}          \newcommand{\ga}{\mathfrak{a}}
\newcommand{\gB}{\mathfrak{B}}          \newcommand{\gb}{\mathfrak{b}}
\newcommand{\gC}{\mathfrak{C}}          \newcommand{\gc}{\mathfrak{c}}
\newcommand{\gD}{\mathfrak{D}}          \newcommand{\gd}{\mathfrak{d}}
\newcommand{\gE}{\mathfrak{E}}
\newcommand{\gF}{\mathfrak{F}}           \newcommand{\gf}{\mathfrak{f}}
\newcommand{\gG}{\mathfrak{G}}           \newcommand{\gog}{\mathfrak{g}}
\newcommand{\gH}{\mathfrak{H}}           \newcommand{\gh}{\mathfrak{h}}
\newcommand{\gI}{\mathfrak{I}}           \newcommand{\gi}{\mathfrak{i}}
\newcommand{\gJ}{\mathfrak{J}}           \newcommand{\gj}{\mathfrak{j}}
\newcommand{\gK}{\mathfrak{K}}            \newcommand{\gk}{\mathfrak{k}}
\newcommand{\gL}{\mathfrak{L}}            \newcommand{\gl}{\mathfrak{l}}
\newcommand{\gM}{\mathfrak{M}}            \newcommand{\gm}{\mathfrak{m}}
\newcommand{\gN}{\mathfrak{N}}            \newcommand{\gn}{\mathfrak{n}}
\newcommand{\gO}{\mathfrak{O}}
\newcommand{\gP}{\mathfrak{P}}             \newcommand{\gp}{\mathfrak{p}}
\newcommand{\gQ}{\mathfrak{Q}}             \newcommand{\gq}{\mathfrak{q}}
\newcommand{\gR}{\mathfrak{R}}             \newcommand{\gr}{\mathfrak{r}}
\newcommand{\gS}{\mathfrak{S}}              \newcommand{\gs}{\mathfrak{s}}
\newcommand{\gT}{\mathfrak{T}}             \newcommand{\gt}{\mathfrak{t}}
\newcommand{\gU}{\mathfrak{U}}             \newcommand{\gu}{\mathfrak{u}}
\newcommand{\gV}{\mathfrak{V}}             \newcommand{\gv}{\mathfrak{v}}
\newcommand{\gW}{\mathfrak{W}}             \newcommand{\gw}{\mathfrak{w}}
\newcommand{\gX}{\mathfrak{X}}               \newcommand{\gx}{\mathfrak{x}}
\newcommand{\gY}{\mathfrak{Y}}              \newcommand{\gy}{\mathfrak{y}}
\newcommand{\gZ}{\mathfrak{Z}}             \newcommand{\gz}{\mathfrak{z}}

\def\ve{\varepsilon} \def\vt{\vartheta} \def\vp{\varphi}  \def\vk{\varkappa}
\def\vr{\varrho}

\def\A{{\mathbb A}} \def\B{{\mathbb B}} \def\C{{\mathbb C}}
\def\dD{{\mathbb D}} \def\E{{\mathbb E}} \def\dF{{\mathbb F}} \def\dG{{\mathbb G}}
\def\H{{\mathbb H}}\def\I{{\mathbb I}} \def\J{{\mathbb J}} \def\K{{\mathbb K}}
\def\dL{{\mathbb L}}\def\M{{\mathbb M}} \def\N{{\mathbb N}} \def\dO{{\mathbb O}}
\def\dP{{\mathbb P}} \def\dQ{{\mathbb Q}} \def\R{{\mathbb R}}\def\S{{\mathbb S}} \def\T{{\mathbb T}}
\def\U{{\mathbb U}} \def\V{{\mathbb V}}\def\W{{\mathbb W}} \def\X{{\mathbb X}}
\def\Y{{\mathbb Y}} \def\Z{{\mathbb Z}}

\def\dk{{\Bbbk}}


\def\la{\leftarrow}              \def\ra{\rightarrow}     \def\Ra{\Rightarrow}
\def\ua{\uparrow}                \def\da{\downarrow}
\def\lra{\leftrightarrow}        \def\Lra{\Leftrightarrow}
\newcommand{\abs}[1]{\lvert#1\rvert}
\newcommand{\br}[1]{\left(#1\right)}

\def\lan{\langle} \def\ran{\rangle}


\def\lt{\biggl}                  \def\rt{\biggr}
\def\ol{\overline}               \def\wt{\widetilde}
\def\no{\noindent}


\let\ge\geqslant                 \let\le\leqslant
\def\lan{\langle}                \def\ran{\rangle}
\def\/{\over}                    \def\iy{\infty}
\def\sm{\setminus}               \def\es{\emptyset}
\def\ss{\subset}                 \def\ts{\times}
\def\pa{\partial}                \def\os{\oplus}
\def\om{\ominus}                 \def\ev{\equiv}
\def\iint{\int\!\!\!\int}        \def\iintt{\mathop{\int\!\!\int\!\!\dots\!\!\int}\limits}
\def\wh{\widehat}
\def\bs{\backslash}
\def\na{\nabla}
\def\ti{\tilde}
\def\hb{\hbar}
\def\cd{\centerdot}
\def\we{\wedge}

\def\sh{\mathop{\mathrm{sh}}\nolimits} \def\ch{\mathop{\mathrm{ch}}\nolimits}
\def\all{\mathop{\mathrm{all}}\nolimits}
\def\Area{\mathop{\mathrm{Area}}\nolimits}
\def\arg{\mathop{\mathrm{arg}}\nolimits}
\def\const{\mathop{\mathrm{const}}\nolimits}
\def\det{\mathop{\mathrm{det}}\nolimits}
\def\diag{\mathop{\mathrm{diag}}\nolimits}
\def\diam{\mathop{\mathrm{diam}}\nolimits}
\def\dim{\mathop{\mathrm{dim}}\nolimits}
\def\dist{\mathop{\mathrm{dist}}\nolimits}
\def\Im{\mathop{\mathrm{Im}}\nolimits}
\def\Iso{\mathop{\mathrm{Iso}}\nolimits}
\def\Ker{\mathop{\mathrm{Ker}}\nolimits}
\def\Lip{\mathop{\mathrm{Lip}}\nolimits}
\def\rank{\mathop{\mathrm{rank}}\limits}
\def\Ran{\mathop{\mathrm{Ran}}\nolimits}
\def\Re{\mathop{\mathrm{Re}}\nolimits}
\def\Res{\mathop{\mathrm{Res}}\nolimits}
\def\res{\mathop{\mathrm{res}}\limits}
\def\sign{\mathop{\mathrm{sign}}\nolimits}
\def\span{\mathop{\mathrm{span}}\nolimits}
\def\supp{\mathop{\mathrm{supp}}\nolimits}
\def\Tr{\mathop{\mathrm{Tr}}\nolimits}
\def\BBox{\hspace{1mm}\vrule height6pt width5.5pt depth0pt \hspace{6pt}}
\def\where{\mathop{\mathrm{where}}\nolimits}
\def\as{\mathop{\mathrm{as}}\nolimits}
\def\1{1\!\!1}



\newcommand\nh[2]{\widehat{#1}\vphantom{#1}^{(#2)}}
\def\di{\diamond}

\def\Oplus{\bigoplus\nolimits}



\def\qqq{\qquad}
\def\qq{\quad}
\let\ge\geqslant
\let\le\leqslant
\let\geq\geqslant
\let\leq\leqslant
\newcommand{\ca}{\begin{cases}}
\newcommand{\ac}{\end{cases}}
\newcommand{\ma}{\begin{pmatrix}}
\newcommand{\am}{\end{pmatrix}}
\renewcommand{\[}{\begin{equation}}
\renewcommand{\]}{\end{equation}}
\def\eq{\begin{equation}}
\def\qe{\end{equation}}
\def\[{\begin{equation}}
\def\bu{\bullet}
\def\ced{\centerdot}
\def\tes{\textstyle}
\def\ci{\circ}


\title[{Trace formulas for Zakharov-Shabat operators }]
{Trace formulas for Zakharov-Shabat  operators}

\date{\today}

\author[Zongfeng Zhang]{Zongfeng Zhang}
\address{Academy for Advance interdisciplinary Studies, Northeast Normal University, Changchun, China, \ Zhangzf@nenu.edu.cn}

\author[Evgeny Korotyaev]{Evgeny Korotyaev}
\address{Department of Analysis,
Saint-Petersburg State University, Universitetskaya nab. 7/9, St. Petersburg, 199034, Russia, \ korotyaev@gmail.com}


\begin{abstract}
We derive trace formulas for Zakharov-Shabat operators on the unit interval with various boundary conditions.
For real smooth potentials, the formulas express endpoint values of the potential components through principal-value sums involving either eigenvalues and norming constants or eigenvalues alone.
We also consider inverse problems for Zakharov-Shabat systems on the finite interval with non-Borg boundary conditions.
\end{abstract}

\maketitle

\section {Introduction and main results \lb{Sec1}}
\setcounter{equation}{0}
\subsection{Introduction}
Trace formulas express quantities associated with a differential
operator in terms of its spectral data. They constitute an important
component of spectral analysis and complement the investigation of
inverse spectral problems. One of the earliest trace formulas in
spectral theory was derived by Gel'fand and Levitan \cite{GL53} for
the Schr\"odinger operator on a finite interval. They considered the
Schr\"odinger equation
$$
-y''+qy=\l y,
$$
subject to the Dirichlet boundary conditions $y(0)=y(1)=0$.
 Here the  potential $q$ is real and  satisfies
$$
q,q''\in C([0,1]), \qqq \int_0^1q(t)dt=0.
$$
Let \(\l_n=\l_n(q)\), \(n\geq1\), denote the eigenvalues of this
problem arranged in increasing order. Recall that
\(\l_n(0)=(n\pi)^2\). Then the following trace formula holds:
$$
\sum_{n=1}^{\infty}
\left(\lambda_n(q)-(n\pi)^2\right)
=-\frac{q(0)+q(1)}4,
$$
where the series converges absolutely.
This identity determines the sum of the endpoint values of $q$ from a single spectrum.
For the Zakharov-Shabat (ZS) system, the potential has two components, and the choice of boundary conditions affects which endpoint quantities can be recovered.
We ask which spectral data determine these quantities and what additional information suffices to determine the entire potential.

Note that Levitan \cite{L64} reproved it again. Later on a lot of
articles were published about it and their proof was based  on the
work of Gel'fand and Levitan \cite{GL53}. Their result demonstrated
that a renormalized spectral sum can be expressed through the
potential and its endpoint values. Dickey \cite{D58} subsequently
developed trace formulas for Sturm-Liouville differential operators,
extending the classical theory beyond the first trace. Trace
formulas for periodic Schr\"odinger operators were determined in
\cite{IM75}. Very interesting results were obtained by Dubrovin
\cite{D75} for recovering finite band periodic potentials via the
differential equation for the spectral data and the trace formula.
Trubowitz \cite{Tr77} extended this results for smooth potentials.
Other kinds of trace formulas were determined for periodic
potentials in \cite{KK95}, \cite{K97}, and  \cite{K97m}, where the
$L^2$ norm of the potentials equals to the Dirichlet integral for
the corresponding quasimomentum and the integral of imaginary part
of quasimomentum on the real line. These trace formulas were used to
obtain two sided estimates of periodic potentials in terms of
corresponding gap lengths \cite{K98}. Later on higher order trace
formulas were obtain in \cite{K06}. These trace formulas were used
to obtain two sided estimates (in the Sobolev norm) of periodic
potentials in terms of corresponding gap lengths. Moreover, two
sided estimates of the Hamiltonian of the periodic KdV equation in
terms of its action variables were obtained. Chelkak and Korotyaev
\cite{KC09} derived trace formulas for the Sturm-Liouville problems
that expresses the Robin boundary parameter in terms of the
eigenvalues and norming constants. For fourth-order operators on the
circle, Badanin and Korotyaev \cite{BK13} established a trace
formula which recovered by the periodic spectrum and the
Dirichlet-type spectra associated with translated coefficients. In
their subsequent work \cite{BK15}, they obtained
Gel'fand-Levitan-type trace formulas on the unit interval. Thus
trace formulas are used in the various mathematical  problems. But
mainly for two cases: 1) the Dubrovin type recovering constructions,
2) the Korotyaev type estimates of spectral data and the norm of
potentials.

A parallel theory has developed for one-dimensional ZS systems; see, in particular, \cite{LS91}. Early trace formulas on
the unit interval were obtained by Abdukadyrov \cite{A67} and
Sadovnichii \cite{S67}. Gr\'ebert and Guillot \cite{GG93}
established periodic Dirac analogues of trace identities for
Schr\"odinger operators, and Korotyaev and Mokeev \cite{KM22}
studied the recovery of Dirac potentials from spectral information.
Further identities involving quasimomentum and spectral gaps appear
in   \cite{K01}, \cite{K05}, \cite{KK95}. These trace formulas were
used to obtain two sided estimates of periodic potentials in terms
of corresponding gap lengths \cite{K96}. Later on higher order trace
formulas were obtain in \cite{K05}. These trace formulas were used
to obtain two sided estimates (in the Sobolev norm) of periodic
potentials in terms of corresponding gap lengths. Moreover, two
sided estimates of the Hamiltonian of the periodic NLS equation in
terms of its action variables were obtained. Korotyaev \cite{K26}
derived trace formulas for Sturm-Liouville problems in impedance
form by recasting them as symmetric ZS systems, a special class of
Dirac systems with anti-diagonal potentials. The results clarify
both the uniqueness of impedance reconstruction and the information
about boundary behavior encoded in different types of spectral
measurements. These developments show how trace formulas can encode
both the magnitude of a potential and its finer spectral structure.

In the present paper we investigate which endpoint quantities can be expressed explicitly from these spectra, either individually or together with the corresponding norming constants.
We consider the ZS systems on the interval $[0,1]$ subject to Dirichlet and Neumann boundary conditions
\begin{equation}
\label{DN}
Jf'+Vf=\l f, \qqq
\begin{aligned}
&f_1(0)= f_1(1)=0, \qqq \{\m_n, n\in \Z\} \ Dirichlet \\
&f_2(0)=\tes f_2(1)=0,  \qqq \{\n_n, n\in \Z\} \ Neumann,
\end{aligned}
\end{equation}
and subject to the mixed boundary conditions:
\begin{equation}
\label{mbc}
Jf'+Vf=\l f, \qqq
\begin{aligned}
&f_1(0)=f_2(1)=0, \qqq \{\t_n, n\in \Z\}
\ mixed, \ 1 \ type \\
&f_2(0)=f_1(1)=0, \qqq \{\vr_n, n\in \Z\}
\ mixed, \ 2 \ type,
\end{aligned}
\end{equation}
where $\l\in\C$. Here and below, $f'$ denotes the derivative with respect to the first variable.
The matrix $J$ and the matrix-valued potential $V$ are given by
$$
\begin{aligned}
J= \ma 0&1\\-1&0\am,\qqq
V=\ma v_1&v_2\\v_2&-v_1\am,\qqq
v=\ma v_1 \\ v_2\am \in \mH:=L^2((0,1),\R)^2.
\end{aligned}
$$
We assume that $v$ belongs to the vector real Hilbert space $\mH$ equipped with the norm $\|v\|^2=\int_0^1 (v_1^2+v_2^2)dx$.

Let $Y(x,\l)=\big(\vt,\vp\big)(x,\l)$ denote the fundamental
matrix solution of the ZS system, normalized by
$Y(0,\l)=\1_2$, where $\1_2$ is the identity $2\ts 2$ matrix.
Its columns are the vector-valued functions $\vt=(\vt_1,
\vt_2)^\top$ and $\vp=(\vp_1, \vp_2)^\top$, which satisfy the
initial conditions
$$
\vt(0,\l)=(1, 0)^\top, \qqq \vp(0,\l)=(0, 1)^\top.
$$
Let $\mu_n$ and $\nu_n$, $n\in \Z$, be the eigenvalues of the
Dirichlet and Neumann problems in \er{DN}, respectively.
Let $\tau_n$ and $\varrho_n$, $n\in \Z$, be the eigenvalues corresponding to the
first and second mixed boundary conditions in \er{mbc}, respectively;
we refer to them as the mixed eigenvalues. All these
eigenvalues are simple and satisfy
$$
\begin{aligned}
& ...<\ol {\tau_1, \varrho_1}<\ol {\mu_1,\nu_1}<\ol {\tau_2, \varrho_2}< \ol
{\mu_2,\nu_2}<...,
\\
& \nu_n,\mu_n=\mu_n^o+o(1),\qq \tau_n, \varrho_n =\tau_n^o+o(1)\qq \as \ n\to \pm \infty,
\end{aligned}
$$
where, for brevity, $\ol {u,v}$ denotes
$\min \{u,v\}\le \max \{u,v\}$, while $\nu_n^o=\mu_n^o=\pi n$ and
$\tau_n^o=\varrho_n^o=\pi (n-{1\/2})$, $n\in \Z$, are the
corresponding unperturbed eigenvalues.
It is known that the fundamental solutions $\vt_j(1,\l)$ and $\vp_j(1,\l)$, $j=1,2$, are entire and have the following Hadamard factorizations:
$$
\begin{aligned}
&\vt_1(1,\l)={\rm v.p.}\prod_{n\in \Z}{\vr_n-\l\/\vr_n^o}, \qqq \vt_2(1,\l)=(\l-\n_0) \ {\rm v.p.}{\prod_{n\in \Z,n\ne0}} {\nu_n-\l\/\nu_n^o}, \\
&\vp_1(1,\l)=(\m_0-\l) \ {\rm v.p.}{\prod_{n\in \Z,n\ne0}}
{\mu_n-\l\/\mu_n^o}, \qqq \vp_2(1,\l)={\rm v.p.}\prod_{n\in
\Z}{\t_n-\l\/\t_n^o},
\end{aligned}
$$
where the products converge uniformly on compact subsets of the
complex plane.

We consider the operator $T_{per} f=Jf'+Vf$ on $L^2(0,2)^2$ wiht 2-periodic conditions $y(0)=y(2)$, where $v$ is 1-periodic and belongs to the real apace $\mH$ on the unit interval.
The spectrum of $T_{per}$ are eigenvalues $\l^\pm_n, n\in\Z$ which satisfy
$$
\begin{aligned}
 ...<&\l^-_{1}\le \l^+_{1}<... \le \l^+_{n-1}<
\l^-_n\le\l^+_{n}<..., \\
& \l^\pm_{n}=\pi n+o(1) \qq \as \qq n\to \pm\infty.
\end{aligned}
$$
Here the equality $\l_n^-=\l_n^+$ means that $\l_n^-$ is a double eigenvalue.
The eigenfunctions corresponding to $\l_{n}^{\pm}$ have period 1 when $n$ is even and they are antiperiodic, $y(x+1)=-y(x),\ x\in\R $, when $n$ is odd.
Introduce the {\it Lyapunov} function $\D(\l,v)={1\/2}\Tr Y(1,\l,v)$. Note that $\D(\l^\pm_n,v)=(-1)^n$.
Furthermore, the eigenvalues $\t_n, \vr_n,$ and $\mu_n, \nu_n$ have the known relations (see Fig. \ref{fig2})
$$
\t_n, \vr_n\in (\l^+_{n-1},\l_{n}^-), \qqq
{\rm and }\ \ \mu_n, \nu_n\in [\l^-_n,\l^+_{n}], \qqq
\forall \ n\in \Z.
$$
\setlength{\unitlength}{1.0mm}
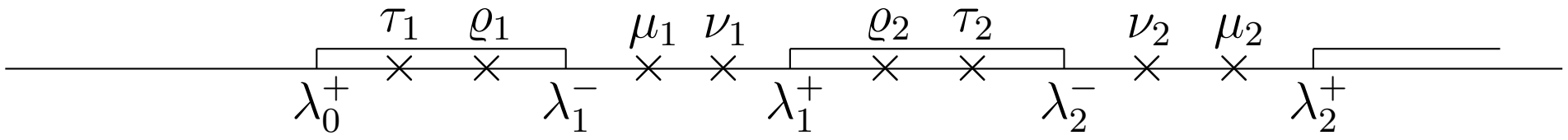
\begin{figure}[h]
\centering
\unitlength 1.0mm 
\begin{picture}(135,25)
\put(5,10){\line(1,0){125.00}}


\put(28,6){$\l_0^+$} \put(30,10){\line(0,1){1.6}}
\put(30,11.6){\line(1,0){20.00}} \put(50,10){\line(0,1){1.6}}
\put(48,6){$\l_1^-$}

\put(35,9){$\ts$} \put(42,9){$\ts$} \put(35,13){$\t_1$}
\put(42,13){$\vr_1$}

\put(55,9){$\ts$} \put(61,9){$\ts$} \put(55,12.5){$\mu_1$}
\put(61,12.5){$\nu_1$}

\put(66,6){$\l_1^+$} \put(68,10){\line(0,1){1.6}}
\put(68,11.6){\line(1,0){22.00}} \put(90,10){\line(0,1){1.6}}
\put(88,6){$\l_2^-$} \put(74,9){$\ts$} \put(81,9){$\ts$}
\put(74,13){$\vr_2$} \put(81,13){$\t_2$}

\put(95,9){$\ts$} \put(102,9){$\ts$} \put(95,12.5){$\nu_2$}
\put(102,12.5){$\mu_2$}

\put(108,6){$\l_2^+$} \put(110,10){\line(0,1){1.6}}
\put(110,11.6){\line(1,0){15.00}}
\end{picture}

\caption{\footnotesize \!\!\! Periodic $\l_n^\pm$, Dirichlet $\mu_n$,
Neumann $\nu_n$ and mixed $\t_n$, $\vr_n$ eigenvalues.} \label{fig2}
\end{figure}

Introduce the real Banach spaces $\ell^p=\ell^p(\Z), p\geq 1$ of real sequences $f=(f_n)_{n\in\Z}$ equipped with the norm $\|f\|_{(p)}^p=\sum |f_n|^p$.
More generally, for $k\ge0$, $\ell^2_k=\ell^2_k(n)$ denotes the Hilbert space of all real sequences $f=(f_n)_{n\in\Z}$ equipped with the norm $\|f\|_{k}^2=\sum_{n\in\Z}|(1+(2\pi n)^{2k}) |f_n|^2$.
Following the book of P\"oschel and Trubowitz \cite{PT87} we define sets $\gJ^o, \gJ^1, \gJ$  of all real, strictly increasing sequences by
$$
\begin{aligned}
&\gJ^o=\Big\{ s\!=\!(s_n)_{n\in \Z}:....<s_1<s_2<....., \qq
s_n\!=\!\mu_n^o\!+\breve{s}_{n\,},\qqq \breve{s}
=(\breve{s}_{n\,})_{n\in \Z}\!\in\!\ell^2 \Big\}, \\
&\gJ^1=\Big\{ s\!=\!(s_n)_{n\in \Z}:...<s_1<s_2<..., \qq
s_n\!=\!\t_n^o\!+\breve{s}_{n\,},\qqq \breve{s}
=(\breve{s}_{n\,})_{n\in \Z}\!\in\!\ell^2 \Big\}, \\
&\gJ=\Big\{ t\!=\!(t_n)_{n\in \Z}:...<t_1<t_2<..., \qq
t_n\!=\tes {\pi n\/2}+\breve{t}_{n\,}, \qqq \breve{t}
=(\breve{t}_{n\,})_{n\in \Z}\!\in\!\ell^2 \Big\}.
\end{aligned}
$$
Note that the mapping $s\lra \breve{s} $ is a natural coordinate map between $\gJ^o$ and some open convex subset $\breve{\gJ}^o=\Big\{ \breve{s}\!=\!(\breve{s}_n)_{n\in \Z}\in\!\ell^2: ...<\mu_1^o+\breve{s}_{1\,}< \mu_2^o+\breve{s}_{2\,}<.....\Big\} $ of $\ell^2$.
We identify $\gJ^o$ and $\breve{\gJ}^o$ using this mapping. Below we refer to $\breve{s}=\!(\breve{s}_n)_{n\in \Z}\in\!\ell^2$ as the standard coordinate system on $\gJ^o$.
As in \cite{PT87} this identification allows to do analysis on $\gJ^o$ as if it was an open convex subset of $\ell^2$.
We have similar standard coordinate systems on $\gJ^1$ and $\gJ$.

Introduce  one-spectral mappings $\mu$ and $\nu$ from $\mH$
into $\gJ^o$ and $\t$ and $\vr$ from $\mH$ into $\gJ^1$ by
$$
v\to \mu=(\mu_n)_{n\in \Z},\ \qq
v\to \nu=(\nu_n)_{n\in \Z},  \qq
v\to \t=(\t_n)_{n\in \Z},\ \qq
v\to \vr=(\vr_n)_{n\in\Z},
$$
For two one-spectra mappings (only for strongly increasing and alternate) we construct standard two-spectra mappings of strongly increasing sequences.
For example, for $\t=(\t_n)_{n\in \Z}\in \gJ^1$ and $\mu=(\mu_n)_{n\in \Z}\in\gJ^o$ such that $....<\t_1<\mu_1<\t_2<\mu_2<...$, we define a two-spectra mapping $\t\star\m: \mH\to \gJ$ by
$$
(\t \star \mu)_{2n}=\m_n, \qqq (\t \star \mu)_{2n-1}=\t_n, \qqq n\in\Z.
$$

\subsection{Trace formulas}
In \cite{KZ26}, the authors obtained some properties for pairs of isomorphic inverse problems: the eigenvalues of the first problem have definite asymptotics if and only if the eigenvalues of the second problems have the corresponding asymptotics.
Starting from the known asymptotics of Dirichlet eigenvalues given in \cite{GG93}, we derive the asymptotics for the remaining eigenvalues.

Following P\"oschel and Trubowitz \cite{PT87}, we introduce the real norming constants $\gr_{n}, \gs_{n}$,  $\gt_{n}, \gu_{n}$ and the corresponding {\it norming} mappings by
\[
\lb{de-norming}
\begin{aligned}
&\gr_n=-\ln|\vp_2(1,\m_n)|,\qqq \gs_n=-\ln|\vt_1(1,\n_n)|, \\
&\gt_n=-\ln|\vp_1(1,\t_n)|,\qqq \gu_n=-\ln|\vt_2(1,\vr_n)|,
\end{aligned}
\]
$$
v\to\gr=(\gr_n)_{n\in\Z},\qq  v\to\gs=(\gs_n)_{n\in\Z},\qq
v\to\gt=(\gt_n)_{n\in\Z},\qq  v\to\gu=(\gu_n)_{n\in\Z}.
$$

\begin{proposition} \lb{P-asym-Eigen}
Let $v, v'\in\mH$ and  let $v_{j}^\pm=v_j(1)\pm v_j(0)$, $j=1,2$. Then

\no i) The eigenvalues $\m_n$, $\n_n$, $\t_n$, and $\vr_n$ have  following asymptotics as $n\to\pm\iy$:
\[
\lb{asym-m}
\m_n(v)=\m_n^o+\tes{1\/2\m_n^o}\big(\|v\|^2+v_2^-\big)+\ell^2_1,
\]
\[
\lb{asym-n}
\n_n(v)=\n_n^o+\tes{1\/2\n_n^o}\big(\|v\|^2-v_2^-\big)+\ell^2_1,
\]
\[
\lb{asym-t}
\t_n(v)=\t_n^o+\tes{1\/2\t_n^o}\big(\|v\|^2-v_2^+\big)+\ell^2_1,
\]
\[
\lb{asym-vr}
\vr_n(v)=\vr_n^o+\tes{1\/2\vr_n^o}\big(\|v\|^2+v_2^+\big) +\ell^2_1.
\]
\no ii) The  norming constants $\gr_n$, $\gs_n$, $\gt_n$, and $\gu_n$ have following asymptotics as $n\to\pm\iy$:
\[
\lb{asym-rs}
\begin{aligned}
&\gr_n(v)=\tes{v_1^-\/2\m_n^o}+\ell^2_1,\qqq
\gs_n(v)=\tes-{v_1^-\/2\n_n^o}+\ell^2_1, \\
&\gt_n(v)=\tes-{v_1^+\/2\t_n^o}+\ell^2_1, \qqq
\gu_n(v)=\tes{v_1^+\/2\vr_n^o}+\ell^2_1.
\end{aligned}
\]
\end{proposition}

\no {\bf Remark.} This proposition records the eigenvalue and norming constant asymptotics used in the trace calculations.
For two isomorphic inverse problems, the asymptotics of the eigenvalues and norming constants for either problem can be obtained from those of the other.

We present trace formulas associated with one-spectra mappings plus norming mappings. This differs from the setting in \cite{K26}.

\begin{theorem}  \lb{T-newtrace}
Let $v, v'\in \mH$. Then for the pairs of spectral data $(\m_n,
\gr_n)_{n\in \Z}, (\n_n, \gs_n)_{n\in \Z}$, $(\t_n, \gt_n)_{n\in
\Z}$,  and $(\vr_n, \gu_n)_{n\in \Z}$ the following trace formulas
hold:
\[
\lb{trace-N}
\begin{aligned}
v_2(1)={\rm v.p.}\sum_{n\in\Z}
\Big(1-{e^{-\gr_n}\/|\dot\vp_1(1,\m_n)|}\Big)
={\rm v.p.}\sum_{n\in\Z}
\Big({e^{-\gs_n}\/|\dot\vt_2(1,\n_n)|}-1\Big) \\
={\rm v.p.}\sum_{n\in\Z} \Big({e^{-\gt_n}\/|\dot\vp_2(1,\t_n)|}-1\Big)
={\rm v.p.}\sum_{n\in\Z} \Big(1-{e^{-\gu_n}\/|\dot\vt_1(1,\vr_n)|}\Big),
\end{aligned}
\]
and
\[
\lb{trace-N2}
\begin{aligned}
v_2(0)={\rm v.p.}\sum_{n\in\Z}
\Big({e^{\gr_n}\/ |\dot\vp_1(1,\m_n)|}-1\Big)
={\rm v.p.}\sum_{n\in\Z}
\Big(1-{e^{\gs_n}\/|\dot\vt_2(1,\n_n)|}\Big) \\
={\rm v.p.}\sum_{n\in\Z}
\Big({e^{\gt_n}\/|\dot\vp_2(1,\t_n)|}-1\Big)
={\rm v.p.}\sum_{n\in\Z}
\Big(1-{e^{\gu_n}\/|\dot\vt_1(1,\vr_n)|}\Big).
\end{aligned}
\]
\end{theorem}

\no {\bf Remark.} Theorem \ref{T-newtrace} expresses both endpoint values of potential in terms of any one of the four spectra and its associated norming constants.
Our proof is based on contour integration.

We consider the trace formulas associated with two-spectral mappings.

\begin{corollary} \lb{C-2maptrace}
Let $v, v'\in\mH$. Let $\z=(\z_n)_{n\in\Z}=\t\star\m$ and $\e=(\e_n)_{n\in\Z}=\vr\star\n$. Then the  following trace identities hold:
\[
\lb{trace-2map}
\begin{aligned}
v_2(0)={1\/2}{\rm v.p.}\sum_{n\in\Z}\Big({1 \/|\dot\gD_1(\z_n)|}-1\Big) ={1\/2}{\rm v.p.}\sum_{n\in\Z}\Big(1-{1\/|\dot\gD_2(\e_n)|}\Big),
\end{aligned}
\]
where $\gD_1=\vp_1(1,\cdot)\vp_2(1,\cdot)$ and $\gD_2=\vt_1(1,\cdot)\vt_2(1,\cdot)$.
\end{corollary}

Note that the authors in \cite{GG93} derived trace formulas associated with the periodic spectrum and Dirichlet spectrum for periodic potentials.
The following theorem gives trace formulas which were represented by one-spectral mappings.

\begin{theorem} \lb{T-trace}
Let $v, v'\in\mH$. Let $v_*=(v_2,-v_1)$.
Then the eigenvalues $\m_n$, $\n_n$, $\t_n$, and $\vr_n$, $n\in\Z$, satisfy
\[
\lb{trace1}
\begin{aligned}
{1\/2}\big(v_1(1)+v_1(0)\big)=-{\rm v.p.}\sum_{n\in\Z}(\m_n(v)-\m_n^o)
={\rm v.p.}\sum_{n\in\Z}(\n_n(v)-\n_n^o), \\
{1\/2}\big(v_1(1)-v_1(0)\big)={\rm v.p.}\sum_{n\in\Z}(\t_n(v)-\t_n^o)
=-{\rm v.p.}\sum_{n\in\Z}(\vr_n(v)-\vr_n^o),
\end{aligned}
\]
and
\[
\lb{trace2}
\begin{aligned}
{1\/2}\big(v_2(1)+v_2(0)\big)
=-{\rm v.p.}\sum_{n\in\Z}(\m_n(v_*)-\m_n^o)
={\rm v.p.}\sum_{n\in\Z}(\n_n(v_*)-\n_n^o), \\
{1\/2}\big(v_2(1)-v_2(0)\big) ={\rm v.p.}\sum_{n\in\Z}(\t_n( v_*)-\t_n^o)
=-{\rm v.p.}\sum_{n\in\Z}(\vr_n( v_*)-\vr_n^o).
\end{aligned}
\]
\end{theorem}

Korotyaev \cite{K25, K19} introduced the four-spectral mapping for Schr\"odinger operators.
The analogous mapping for ZS operators we construct here follows the construction in \cite{KZ26}.
Using four one-spectral mappings for ZS operators, we define the four-spectral mapping $\gf: \mH\to \ell^2$ by
\begin{equation}
\label{4-map}
\tes v\to \gf(v)=(\gf_n(v))_{n\in \Z}, \qq
\gf_{2n-1}={1\/2}(\vr_n-\t_n), \qqq
\gf_{2n}={1\/2}(\nu_n -\mu_n), \ \ \ \ \ n\in \Z.
\end{equation}
We sometimes write $\mu_n(v), \nu_n(v),...$ instead of $\mu_n, \nu_n,...$, when several potentials are being dealt with.
The next corollary gives the trace formulas associated with four-spectral mapping.

\begin{corollary} \lb{C-4maptrace}
Let $v, v'\in\mH$ and let $\gf=(\gf_n)_{n\in\Z}$ be defined by \er{4-map}. Then we have
\[
\lb{trace-4map}
{1\/2}(v_1(1)+v_1(0))={\rm v.p.}\sum_{n\in\Z} \gf_{2n}, \qqq -{1\/2}(v_1(1)-v_1(0))={\rm v.p.}\sum_{n\in\Z} \gf_{2n-1}.
\]
\end{corollary}

\subsection{Non-Borg boundary conditions}
We now turn to the recovery of the entire potential.
Borg's theorem \cite {B46} identifies a classical two-spectra configuration for which a Sturm-Liouville potential is uniquely determined: the two problems share one endpoint condition and carry distinct conditions at the other endpoint.
We present Borg's theorem in the form proposed by Levinson \cite {L49}.
Consider Sturm-Liouville problems on $[0,\pi]$ subject to boundary Borg conditions, defined for some $\a, \b, \g\in\R$ by
\[
\lb{equation1}
-y''+qy=\l y, \qqq y(0)\cos\a+y'(0)\sin\a=0,\qq y(\pi)\cos\b+y'(\pi)\sin\b=0,
\]
\[
\lb{equation2}
\begin{aligned}-y''+qy=\l y, \qqq y(0)\cos\a+y'(0)\sin\a=0,\qq y(\pi)\cos\g+y'(\pi)\sin\g=0,
\end{aligned}
\]
Let the two spectrum of \er{equation1} and \er{equation2} be given, and suppose that $\sin(\b-\g)\neq0$.
Then the potential is unique determined.


The pairs $(\m,\n)$ and $(\t,\vr)$ considered in \er{DN} and \er{mbc}, respectively, correspond to boundary conditions that differ at both endpoints.
They therefore constitute non-Borg configurations.
Spectral mappings associated with such non-Borg configurations are referred to as ``non-Borg mappings".
The relevant question is: what additional information, when combined with either pair, guarantees unique recovery of the potential for ZS system.

The first main result answers this question by supplementing a pair of spectra with a sequence of signs.
For every $v\in\mH$, either of the following collections determines $v$ uniquely:
$$
\begin{aligned}
\Big\{\m_n, \n_n, \sign(\t_n-\vr_n) \Big\}, \qqq
\Big\{\t_n, \vr_n, \sign(\m_n-\n_n) \Big\}.
\end{aligned}
$$
We define the mapping $\f(h)=(\f_n(h))_{n\in\Z}$ for a sequence $h=(h_n)_{n\in\Z}$ by
\[
\lb{remap}
\begin{aligned}
\f_n(h)=\sign h_n,\qqq n\in\Z.
\end{aligned}
\]
We also define the {\it shifting mapping} $\cS:\gJ^o\to\gJ^1$ by
\[
\lb{Def-S}
\tes (\cS z)_n=z_n-{\pi\/2},\qq z=(z_n)_{n\in \Z}\in \gJ^o, \qq
n\in \Z,
\]
and introduce the multiplication operators $\gF$ on $\mH$ by
\[
\lb{Def-F}
\gF v=e^{\pi xJ} v.
\]

\begin{theorem}\lb{T-DN+M}
i) Let $v\in\mH$. The collection of eigenvalues $\m_n(v), \n_n(v)$ and $\sign(\t_n(v)-\vr_n(v))$ for all $n\in\Z$ determine the potential $v$ uniquely.

\no ii) Let $v\in\mH$. Let the eigenvalues $\t_n(v), \vr_n(v)$ and
$\sign(\m_n(v)-\n_n(v))$ be given for all $n\in\Z$. Then the potential $v$ is uniquely determined.

\no iii) Let $\cS$ and $\gF$ be defined in \er{Def-S} and \er{Def-F}, respectively.
The mappings $\m \ts \n \ts \f(\t-\vr)$  and
$\t \ts \vr \ts \f(\m-\n)$ satisfy
$$
\t \ts \vr =\cS\ci(\m\ts \n)\ci \gF^*,\qqq \f(\t-\vr)=  \f(\m-\n)\ci \gF^*.
$$
\end{theorem}

\no {\bf Remark.} i) Related non-Borg inverse problems for Schr\"odinger operators on the unit intervals are discussed in \cite{Pi02} and \cite{K19}.
ii) The four-spectra mapping for the ZS operators defined in \er{4-map} is also the non-Borg mapping.
It was constructed and investigated in \cite{KZ26}, where other non-Borg mappings associated with ZS operators were also considered.

\section{Preliminary results  \lb{Sec2}}
\setcounter{equation}{0}
\subsection{Asymptotics of fundamental matrix solutions}
For each $(\l,v)\in \C\ts \mH_\C$, let $Y(x,\l,v)$ be the fundamental matrix solution of the following initial-value problem
\[
\lb{EQ}
JY'+VY=\l Y , \qqq Y(0,\l,v)=\1_2, \qqq x\in[0,1].
\]
We write $Y(x)=Y(x,\l,v)$ and $V_x=V(x)$, and denote the free fundamental matrix by $Y_0(x)=e^{-\l xJ}$.
By variation of constants, \(Y(x)\) satisfies the Volterra integral equation
$$
Y(x)=Y_0(x)+\int_0^xe^{-\l J(x-t)}JV_tY(t)dt.
$$
Write $V_x=V(x)$ and denote $W_x=JV_x^2-V_x'$.
Define
$$
\mB_v=\{\l\in\C\setminus\{0\}:|\l|\ge \|v\|_{\iy}\}.
$$
Let $\ve=(2\l)^{-1}$, $a_x=\1_2-\ve V_x$ and $\z=e^{|\Im\l|}$.
Then we have, as $|\l|\to+\iy$,
\[
\lb{ea1}
\begin{aligned}
a_x^{-1}=\1_2+\ve V_x+\ve^2 V_x^2+..., \qqq \text{and} \qqq
|a_x^{-1}-\1_2-\ve V_x|\le 2|\ve|^2|v(x)|^2.
\end{aligned}
\]
We recall from \cite{K26} the asymptotic for the fundamental matrix solution with smooth potential.

\begin{lemma}  \lb{Tasp}
Let $v,v'\in \mH$ and $\l\in\mB_v$. Then the fundamental matrix solution $Y(x)$ of the equation \er{EQ} has the form
\[
\lb{ass1}
\begin{aligned}
Y(x)=X_o(x)+\ve a_x^{-1}\int_0^xe^{\l J(t-x)}W_tY(t)dt.
\end{aligned}
\]
Iterating \er{ass1} once gives the exact identity
$$
\begin{aligned}
Y(x)=X_o(x)+\ve X_1(x)+\ve^2 X_2(x),
\end{aligned}
$$
with $X_o(x)=a_x^{-1}Y_0(x)a_0$ and
$$
\begin{aligned}
X_1(x)=a_x^{-1}\int_0^x e^{\l J(t-x)}W_tX_{o}(t)dt,\qq
X_2(x)=a_x^{-1}\int^x_0 e^{\l J(t-x)} W_t a_t^{-1}\Big(\int^t_0e^{\l J(s-t)}W_sY(s)ds\Big)dt.
\end{aligned}
$$
\end{lemma}

Expanding \(a_1^{-1}\) \er{ea1} gives
$$
\begin{aligned}
X_o(1):=a_1^{-1}Y_0(1)a_0=Y_0(1)+\ve K_1+\ve^2O(\z), \qqq \text{where} \qqq K_1=V_1Y_0(1)-Y_0(1)V_0,
\end{aligned}
$$
as $|\l|\to+\iy$ with $\l\in\mB_v$. We next state the asymptotic expansion of $Y(1,\l,v)$ from \cite{K26}.

\begin{lemma}  \lb{L-asym-F}
Let $v,v'\in \mH$. As $|\l|\to+\iy$ for $\l\in\mB_v$, the fundamental matrix solution $Y(x,\l,v)$ of the equation \er{EQ} has the following asymptotics
\[
\lb{asym-Funds}
\begin{aligned}
Y(1)=Y_0(1)+\ve(K_1+ K_2 )+\ve^2O(\z), \\
K_1=V_1Y_0(1)-Y_0(1)V_0, \\
K_2=e^{-\l J}\Big(J\|v\|^2-\mF(V')(\l) \Big),
\end{aligned}
\]
where $\mF(G)(\l)=\int^1_0e^{2x\l J}G(x)dx$ for integrable matrix-valued functions \(G\). Denote $c=\cos\l$, $s=\sin\l$, we also obtain the explicit matrix expansion
\[
\lb{ass4}
\begin{aligned}
Y(1)=\ma c & -s \\ s & c\am+\ve\ma cv_1^-+s(\|v\|^2+v_2^+) & -sv_1^++c(\|v\|^2+v_2^-) \\ -sv_1^+-c(\|v\|^2-v_2^-) & -cv_1^-+s(\|v\|^2-v_2^+) \am +\ve o(\z),
\end{aligned}
\]
where the remainder estimates are uniform for each fixed $v$.
\end{lemma}

\subsection{Isomorphic inverse problems}
We use RAB to abbreviate real-analytic bijection. We introduce a theorem for four-spectra mapping proved in \cite{KZ26}.

\begin{theorem}
\label{L-4map}
The four-spectral mapping $\gf: \mH\to \ell^2$ defined by \er{4-map}, is a RAB from $\mH$ onto $\ell^2$.
\end{theorem}

To relate the spectral mappings associated with different boundary conditions, we introduce three transformations of the potential.
Denote $\1_-=-\1_2$. Recall that $J_1=\ma 1&0\\0&-1\am$.
We define a reflection $\cR$  and reflection-type operators $\cR_1, \cR_2$ acting on $\mH$ by
$$
(\cR v)(x)= v(1-x),\qq x\in[0,1], \qq {\rm and} \qqq
\cR_1=J_1\cR,  \qqq  \cR_2=-\cR_1.
$$
We recall the isomorphism for the basic boundary value problems established in \cite{KZ26}.

\begin{theorem}
\label{T-iso1}

\no i) The two-spectra mappings $\t\star\m$, $\varrho\star\n$,
$\varrho\star\m$, and $\t\star\n$ from $\mH$ to $\gJ$ are mutually
isomorphic.
Each of them is a RAB from $\mH$ onto $\gJ$, and they satisfy
$$
\begin{aligned}
\t\star \m=(\varrho\star \n)\circ \1_-=(\varrho\star \m)\circ \cR_1=(\t\star
\n)\circ \cR_2.
\end{aligned}
$$
\no ii) Each of the mappings $\m\ts(\pm\gr)$ and $\n\ts(\pm\gs)$ is a RAB from $\mH$ onto $\gJ^o\times\ell^2$.
Moreover, they are isomorphic and satisfy
$$
\m\ts \gr =(\n \ts \gs )\circ \1_-
=(\m \ts (-\gr) )\circ \cR_1=(\n \ts (-\gs) )\circ \cR_2.
$$
\no iii) Each of the mappings $\t\ts(\pm\gt)$ and $\vr\ts(\pm\gu)$ is a RAB from $\mH$ onto $\gJ^1\times\ell^2$.
Moreover, they are isomorphic and satisfy
$$
\t\ts \gt =(\vr \ts \gu )\circ \1_-
=(\vr \ts (-\gu) )\circ \cR_1=(\t \ts (-\gt) )\circ \cR_2.
$$
\end{theorem}

\no {\bf Remark.} The operators $\1_-, \cR_1,\cR_2$, acting on $\mH$ to itself, transform the potential \(v\) and induce corresponding transformations of the eigenvalues, norming constants.

Theorem \ref{T-iso1} gives separate relations for the Dirichlet and Neumann data and for the two sets of mixed data. The next theorem connects these two pairs by applying the bijection \(\cS\) to the eigenvalue sequences (from \cite{KZ26}).

\begin{theorem}\label{T-shiftmap}
Let $\cS:\gJ^o\to\gJ^1$ be a bijection defined by \er{Def-S}.
Each of the mappings $(\cS\m)\ts \gr, (\cS\n)\ts \gs, \t \ts \gt$ and $\vr \ts \gu$ is a RAB from $\mH$ onto $\gJ^1\ts\ell^2$, and they satisfy
$$
(\cS\m)\ts\gr=(\t\ts\gt)\ci\gF=((\cS\n)\ts\gs)\ci \1_- =(\vr\ts\gu)\ci \1_-\ci \gF.
$$
\end{theorem}

We now turn to the corresponding transformation formulas for the fundamental matrix solution established in \cite{KZ26}.

\begin{lemma} \lb{L-FS}
Let $v\in\mH$. Then the fundamental solutions $\vt=\vt(x,\l,v)$, $\vp=\vp(x,\l,v)$ satisfy
\[
\lb{fs0}
\begin{aligned}
\ma\vt_1 &\vp_1 \\ \vt_2&\vp_2\am=\ma\vp_2&-\vt_2\\ -\vp_1&\vt_1\am\ci \1_-
=\ma\vp_2&\vp_1 \\ \vt_2&\vt_1\am\ci\cR_1=\ma \vt_1& -\vt_2 \\ -\vp_1&\vp_2\am \ci\cR_2\\
\end{aligned}.
\]
and
\[
\lb{Ca1}
\ma \vt_1 & \vp_1 \\ \vt_2 & \vp_2\am (x,\l,v)
=\ma -\vt_2 & -\vp_2 \\ \vt_1 & \vp_1\am (x,\l-{\pi\/2}, \gF (v)).
\]
\end{lemma}

\subsection{Even extention}
Let $\wt\mH=L^2([0,2],\R)^2$, and define the even-odd subspaces by
$$
\wt\mH_{eo}=\big\{v\in \wt\mH: v_1(2-x)=v_1(x), \qq v_2(2-x)=-v_2(x), \qq \text{a.e.} \ \ x\in(0,2)\big\}.
$$
For the vector $v\in\mH$, we define the even-odd extension $\cE :v\to \wt v$ from $\mH$ to $\wt\mH_{eo}$ and the corresponding matrix $\wt V$ by
\[
\lb{evenV}
v=\ma  v_1\\ v_2\am\to
\cE v=\wt v=\ma \wt v_1\\ \wt v_2\am,\qqq \qq
\wt V=\ma \wt v_1&\wt v_2\\ \wt v_2&-\wt v_1\am,
\]
where
\[
\lb{wt-v}
\wt v(x)=v(x), \qq x\in(0,1),  \qqq  \text{and} \qqq
\wt v(x)=J_1v(2-x), \qq x\in(1,2).
\]
For the matrix $\wt V$ given by \er{evenV} we introduce an operator $\wt T_{per}y=J y'+\wt Vy$ with 4-periodic boundary conditions.
Let $\wt \l_n^\pm, n\in \Z$ be the eigenvalues of $\wt T_{per}$.
We label them by the standard way
$$
\cdots<\wt \l^-_{n-1}\le\wt\l^+_{n-1} <\wt\l^-_{n}\le\wt\l^+_{n}<\cdots,
$$
where the equality $\wt\l_n^-=\wt\l_n^+$ means that $\wt\l_n^-$
is a double eigenvalue.
Here $\wt \l^\pm_{2n}$ are the 2-periodic eigenvalues on $[0,2]$, and $\wt \l^\pm_{2n+1}$ are the anti 2-periodic eigenvalues on $[0,2]$.
They satisfy the following asymptotics
$$
\wt \l^\pm_n=\tes{n\pi\/2}+o(1) \qqq \text{as} \ \ \ n\to\pm\iy.
$$
Denote by $\wt \g_n=(\wt \l_n^-,\wt \l_n^+)$ the \(n\)th spectral gap, with length $|\wt \g_n|\ge0$.
We also consider the Dirichlet and Neumann problems for the same differential expression on \([0,2]\), with the boundary conditions
$$
Jf'+\wt Vf=\l f,\qqq
\begin{aligned}
\qqq & f_1(0)=f_1(2)=0, \qq \{\wt\m_n, n\in \Z\} \ Dirichlet
\\
& f_2(0)=f_2(2)=0,  \qq \{\wt\n_n, n\in \Z\} \ Neumann
\end{aligned}\ \ \ .
$$
Let $\wt \mu_n=\m_n(\wt v)$ and $\wt\nu_n=\n_n(\wt v)$, $n\in\Z$, denote their eigenvalues, respectively.
The following lemma relates the spectra of the extended potential \(\wt v\) to the four spectra of \(v\). We recall it from \cite{KZ26}.

\begin{lemma} \lb{L-evenext}
Let $\cE:\mH\to\wt\mH_{eo}$ be an even-odd extension defined in \er{evenV}-\er{wt-v}.
Then the Dirichlet  $\wt \m_{n}$ and the Neumann eigenvalues $\wt \n_n,$ and 4-periodic eigenvalues $\wt \l_n^\pm$ satisfy
$$
(\wt \m_{2n-1},\wt \m_{2n},\wt \n_{2n-1},\wt \n_{2n})\circ\cE=(\t_n,\m_n,\vr_n,\n_n),
$$
\[
\lb{3.23}
\left\{
\begin{aligned}
&\{\wt \l_{2n-1}^-,\wt \l_{2n-1}^+\}\circ\cE=\{\vr_{n},\t_{n}\}\circ\cR_1
=\{\vr_{n},\t_{n}\}\circ\cR_2 \\
&\{\wt \l_{2n}^-,\wt \l_{2n}^+\}\circ\cE=\{\m_{n},\n_{n}\}\circ\cR_1
=\{\m_{n},\n_{n}\}\circ\cR_2
\end{aligned}
\right.   ,
\]
for all $n\in\Z$, where $\{\x,\z\}$ denotes an unordered pair counted with multiplicity.
\end{lemma}

\section{Proof of the main results   \lb{Sec3}}
\setcounter{equation}{0}

\no {\bf Proof of Theorem \ref{T-DN+M}.} i) Let $v\in\mH$, and
let $\wt v\in\wt\mH_{ev}$ be its even-odd extension defined in \er{evenV}.
Let $\vt(x,\l,\wt v)$ and $\vp(x,\l,\wt v)$ be
the fundamental solutions of
\[
\lb{3.10}
J y'+\wt V(x)y=\l y, \qqq \l\in\C,
\]
with initial conditions $\vt(0,\l,\wt v)=(1,0)^\top$ and $\vp(0,\l,\wt v)=(0,1)^\top$, respectively.
Define the Lyapunov function $\D(\l,\wt v)={1\/2}(\vt_1(2,\l,\wt v)+\vp_2(2,\l,\wt v))$.
By \er{3.23},  the eigenvalue sequences $\{\m_n\}$, $\{\n_n\}$, $\{\t_n\}$, and $\{\vr_n\}$ form all 4-periodic eigenvalues $\wt\l^\pm_n,~n\in\Z$ of the equation \er{3.10}. These eigenvalues are precisely the zeros of $\D^2(\l,\wt v)-1$.

Suppose that the Dirichlet and Neumann spectra $\m_n,\n_n, n\in\Z$ are given.
By \er{3.23}, they form all periodic eigenvalues $\wt\l^\pm_{2n},~n\in\Z$ of \er{3.10}, which are precisely the zeros of the function $\D(\l,\wt v)-1$, counted with multiplicity.
The Hadamard factorization for $\D(\l,\wt v)-1$ is therefore given by the following formula
$$
\D(\l,\wt v)-1=-{1\/2}(\wt\l^-_0-\l)(\wt\l^+_0-\l)
{\rm v.p.}\prod_{n\in\Z, n\neq0}{(\wt\l^-_{2n}-\l)
(\wt\l^+_{2n}-\l)\/(2n\pi)^2}.
$$
This product determines all of the function $\D(\l,\wt v)+1$, which gives the unordered pairs $\{\l^\pm_{2n-1}, n\in\Z\}=\{\t_n, \vr_n, n\in\Z\}$.
Given \(\sign(\t_n-\vr_n)\) for all \(n\in\Z\), we can recover the full mixed spectral.
The four spectra thus determine the potential $v$ uniquely by Theorem \ref{L-4map}.

ii) Theorem \ref{T-shiftmap} yields the following identities for the components of the four one-spectra mappings:
\[
\lb{trans}
(\t_n,\vr_n)\ci\gF=\big((\cS\m)_n,(\cS\n)_n\big), \qqq \phi_n(\t-\vr)=\phi_n\big(\cS\m-\cS\n\big)\ci \gF^*, \qqq \forall~ n\in\Z.
\]
By the first identity above, the two mixed spectra determine the Dirichlet and Neumann spectra through the bijection \(\cS\) and the unitary transformation \(\gF\).
The conclusion now follows from part i).

iii) Part iii) follows from \er{trans}.        \BBox

The asymptotics of eigenvalues and norming constants for ZS operators has been studied extensively. See, for example, \cite{KST18}, \cite{K08}, \cite{R21}.
We now derive the estimates needed below for smooth potentials.

\no {\bf Proof of Proposition \ref{P-asym-Eigen}.} i) Let $v,v'\in \mH$. The Dirichlet eigenvalue asymptotics \er{asym-m} are given in Theorem 1.1 of \cite{GG93}.
By Theorem \ref{T-iso1}, the one-spectral mappings $\m$ and $\n$ are isomorphic, as are $\t$ and $\vr$.
In particular, their components satisfy
\[
\lb{iso-n&vr}
(\t_n, \m_n)\ci\1_-=(\vr_n,\n_n).
\]
Let $p=\1_-v$. Then \er{iso-n&vr}, together with identities \er{asym-m}, yield
$$
\n_n(p)=\m_n(-p)=\n_n^o+\tes{1\/2\n_n^o} \big(\|p\|^2-p_2^-\big)+\ell^2_1,
$$
which proves \er{asym-n}.
To obtain the expansion for \(\t_n\), we use the isomorphism given by Theorem \ref{T-shiftmap}. Let $u=\gF v$.
The components of four spectra satisfy
\[
\lb{iso-m&t}
(\t_n,\vr_n)\ci\gF=((\cS\m)_n,(\cS\n)_n).
\]
Combining \er{iso-m&t} with \er{asym-m} and \er{asym-n}, we obtain
$$
\t_n(u)=\cS\m_n(\gF^* u)=\t_n^o+{1\/2\t_n^o} \big(\|u\|^2-u_2^+\big)+\ell^2_1,
$$
$$
\vr_n(u)=\cS\n_n(\gF^* u)=\vr_n^o+{1\/2\vr_n^o} \big(\|u\|^2+u_2^+\big)+\ell^2_1.
$$
which prove \er{asym-t} and \er{asym-vr}.

ii) Let $\ve_n=\mu_n-\mu_n^0$.
By \er{asym-m}, $\ve_n=O(|n|^{-1})$ as $|n|\to +\iy$.
Moreover, part i), together with the asymptotic \er{ass4} in Lemme \ref{L-asym-F}, yield:
\[
\lb{exprn}
\begin{aligned}
e^{-\gr_n}&=(-1)^n\vp_2(1,\mu_n) \\
&=(-1)^n\Big(\cos\m_n-\frac{1}{2\m_n}\left(v_1^- \cos\mu_n + v_2^+\sin\mu_n-\|v\|^2\sin\mu_n\right)+\ell^2_1\Big) \\
&= \cos\ve_n \Big(1-{v_1^-\/2\mu_n^o}+O(\varepsilon_n^2)\Big) - {\sin\ve_n\/2\mu_n^o}\left(v_2^+-\|v\|^2\right)+\ell^2_1 \\
&=1-{v_1^-\/2\mu_n^o}+\ell^2_1,
\end{aligned}
\]
Taking the negative logarithm in \er{exprn}, we obtain
\[
\lb{gr}
\gr_n(v)=\tes-\ln|\vp_2(1,\m_n)|=-\ln|1-{v_1^- \/2\m_n^o} +\ell^2_1|={v_1^- \/2\m_n^o}+\ell^2_1.
\]
Let $p=-v$. By the previous identity and norming constant identity in Theorem \ref{T-iso1} (ii), we deduce that
$$
\gs_n(p)=\gr_n(-p)=\tes -{p_1^-\/2\m_n^o}+\ell^2_1.
$$
Combining this with \er{gr}, we obtain the first line of \er{asym-rs}.
Let $u=\gF v$.
The norming-constant identities in Theorem \ref{T-shiftmap} give
$$
\gt_n(u)=\gr(\gF^*u)=\tes -{u_1^+\/2\t_n^o}+\ell^2_1, \qqq
\gu_n(u)=\gs(\gF^*u)=\tes {u_1^+\/2\t_n^o}+\ell^2_1.
$$
These prove the second line in \er{asym-rs}.    \BBox

\no {\bf Proof of Theorem \ref{T-newtrace}.} We define functions
$$
h(\l)={\vp_2(1,\l) \/ \vp_1(1,\l)}, \qqq h_o(\l)=-{\cos\l \/ \sin\l}.
$$
It is know that functions $h$ and $h_o$ are meromorphic with simple real poles $\m_n$ and $\m_n^o$, respectively, for $n\in\Z$.
Therefore, $(-1)^{n-1}\dot\vp_1(1,\m_n)>0$ and $e^{-\gr_n}=(-1)^n\vp_2(1,\m_n)$ gives
$$
\res_{\m_n} h(\l)={\vp_2(1,\m_n)\/\dot\vp_1(1,\m_n)} ={e^{-\gr_n}\/-|\dot\vp_1(1,\m_n)|}.
$$
For each $n\in\Z$, let $s=\l-\m_n^o$. The Laurent expansions as $s\to 0$ are
$$
h_o(\l)=-{1\/s}+{s\/3}+O(s^3), \qqq
h_o^2(\l)={1\/s^2}-{2\/3}+O(s^2), \qqq
{1\/\l}={1\/\m_n^o}-{s\/(\m_n^o)^2}+O(s^2).
$$
It follows that
\[
\lb{res}
\sum_{n\in\Z}\res_{\m_n^o} {h_o(\l)\/\l}=0-\sum_{n\neq 0}{1\/n\pi}=0, \qqq
\sum_{n\in\Z}\res_{\m_n^o} {h_o^2(\l)\/\l}=-{2\/3}-\sum_{n\neq 0}{1\/n^2\pi^2}=-1.
\]
Consider the contour $\G_k=\{\l: |\l|={\pi k+{1\/2}}\}$ where $k$ is a positive integer.
Denote $A=v_2^-+\|v\|^2$, $B=v_2^+-\|v\|^2$, $c=\cos\l$, $s=\sin\l$.
The contours \(\G_k\) stay a fixed positive distance from \(\pi\Z\). Thus \(|\sin\l|\) is bounded below by a positive constant times \(e^{|\Im\l|}\) on \(\G_k\), and \(h_o\) is uniformly bounded there.
Dividing the expansions for \(\vp_2(1,\l)\) and \(\vp_1(1,\l)\) in \er{ass4}, we obtain, uniformly on \(\G_k\)
$$
\begin{aligned}
h(\l)&={c-\ve(cv_1^-+sB)+o(\ve\z)\/-s+ \ve(cA-sv_1^+)+o(\ve\z)} \\
&=\Big(h_o(\l)-{\ve v_1^-}h_o(\l)+{\ve B}+o(\ve)
\Big)\Big(1-\ve{Ah_o(\l)}-\ve{v_1^+}+o\big({\ve}\big)\Big)
\\
&=h_o(\l)+\ve B-\ve{Ah_o^2(\l)}-2\ve{v_1(1)h_o(\l)} +o\big(\ve\big),
\end{aligned}
$$
where $\ve=1/2\l$.
Denote $H_k={1\/2\pi i}\int_{\G_k}\big(h(\l)-h_o(\l)\big)d\l$.
Applying the residue theorem to $H_k$ and using \er{res} yields
\[
\label{xSumRes}
\begin{aligned}
H_k={B\/2}-{A\/2}\cdot\sum_{-k}^k \res_{\m_n^o}{h_o^2(\l)\/\l}+o(1)={A+B\/2}
+o(1)=v_2(1)+o(1), \qqq \text{as} \ \ k\to \iy.
\end{aligned}
\]
Moreover, for sufficiently large \(k\), the residue theorem applied directly to $h-h_0$ gives
$$
\begin{aligned}
H_k=\sum_{n=-k}^k
\Big(\res_{\m_n}h(z)-\res_{\m_n^o}h_0(z)\Big)
=\sum_{-k}^k\Big(1+{\vp_2(1,\m_n)\/\dot\vp_1(1,\m_n)}\Big)
=\sum_{-k}^k\Big(1-{e^{-\gr_n}\/|\dot\vp_1(1,\m_n)|}\Big).
\end{aligned}
$$
Comparing this with \er{xSumRes} and letting \(k\to\iy\) proves the first identity \er{trace-N}.

Let $p=\1_-v$.
The components of one-spectral mappings $\m$, $\n$, $\t$, $\vr$ satisfy \er{iso-n&vr}.
Combining the transformation formula \er{fs0} with the definition of \(\gs_n\), we obtain
$$
\begin{aligned}
{\vp_2(1,\m_n(-p))\/ \dot\vp_1(1,\m_n(-p))}
=-{\vt_1(1,\n_n(p))\/ \dot\vt_2(1,\n_n(p))}
=-{e^{-\gs_n(p)}\/ |\dot\vt_2(1,\t_n(p))|}
\end{aligned}
$$
Substituting this identity into the first trace identity in \er{trace-N} yields the second.
Let $u=\gF v$.
Evaluating \er{Ca1} at $\l=\m_n(v)$ and combining identity \er{iso-m&t} with the definition of $\gt_n$, $\gu_n$, we obtain
$$
\begin{aligned}
{\vp_2(1,(\cS\m)_n(\gF^* u))\/ \dot\vp_1(1,(\cS\m)_n(\gF^* u))} =-{\vp_1(1,\t_n(u))\/ \dot\vp_2(1,\t_n(u))} =-{e^{-\gt_n(u)}\/ |\dot\vp_2(1,\t_n(u))|},
\end{aligned}
$$
and
$$
\begin{aligned}
{\vt_1(1,(\cS\n)_n(\gF^* u))\/ \dot\vt_2(1,(\cS\n)_n(\gF^* u))}
=-{\vt_2(1,\vr_n(p)) \/\dot\vt_1(1,\vr_n(p))}
={e^{-\gu_n(p)}\/ |\dot\vt_1(1,\vr_n(p))|}.
\end{aligned}
$$
These two relations, together with the first trace identity, yield the remaining identities in \er{trace-N}.

To prove \er{trace-N2}, we apply the trace identities in \er{trace-N} for potential $w=\cR_1v$.
By Theorem \ref{T-iso1}, the components of norming mappings satisfy
$$
(\gr_n,\gs_n,\gt_n,\gu_n)=(-\gr_n,-\gs_n,-\gt_n,-\gu_n)\ci\cR_1.
$$
Using the reflection formulas for the fundamental solutions in \er{fs0}, we rewrite the Dirichlet and Neumann terms in the first line of \er{trace-N} in terms of \(w\):
$$
\begin{aligned}
{\vp_2(1,\m_n(\cR_1^* w))\/ \dot\vp_1(1,\m_n(\cR_1^* w))} ={\vp_2^{-1}(1,\m_n(w))\/ \dot\vp_1(1,\m_n(w))} =-{e^{\gr_n(w)}\/ |\dot\vp_1(1,\m_n(w))|},
\end{aligned}
$$
$$
\begin{aligned}
{\vt_1(1,\n_n(\cR_1^* w))\/ \dot\vt_2(1,\n_n(\cR_1^* w))}
={\vt_1^{-1}(1,\n_n(w))\/ \dot\vt_2(1,\n_n(w))}
={e^{\gs_n(w)}\/ |\dot\vt_2(1,\n_n(w))|}.
\end{aligned}
$$
The same argument applied to the second line of \er{trace-N} yields the following relations for the mixed spectral terms
$$
\begin{aligned}
{\vp_1(1,\t_n(\cR_1^* w))\/ \dot\vp_2(1,\t_n(\cR_1^* w))}=-{\vt_2^{-1}(1,\vr_n(w))\/ \dot\vt_1(1,\vr_n(w))} ={e^{\gu_n(w)}\/ |\dot\vt_1(1,\vr_n(w))|},
\end{aligned}
$$
$$
\begin{aligned}
{\vt_2(1,\vr_n(\cR_1^* w))\/ \dot\vt_1(1,\vr_n(\cR_1^* w))}
={\vp_1^{-1}(1,\t_n(w))\/ \dot\vp_2(1,\t_n(w))}
={e^{\gt_n(w)}\/ |\dot\vp_2(1,\t_n(w))|}.
\end{aligned}
$$
Substituting these four relations into (1.22) and expressing the endpoint values in terms of \(w\), we obtain \er{trace-N2}.            \BBox \\

\no {\bf Proof of Corollary \ref{C-2maptrace}.}
Denote $\z=(\z_n)_{n\in\Z}=\t\star\m$ and $\gD_1(\cdot)=\vp_1(1,\cdot)\vp_2(1,\cdot)$.
Averaging the identities for the spectra \(\t\) and \(\m\) and using the definitions of the norming constants in \er{de-norming}, we obtain the following representation:
\[
\lb{trace-tm}
\begin{aligned}
v_2(0)&={1\/2}{\rm v.p.}\sum_{n\in\Z} \Big({e^{\gt_n}\/|\dot\vp_2(1,\t_n)|}-1 +({e^{\gr_n}\/|\dot\vp_1(1,\m_n)|}-1)\Big) \\
&={1\/2}{\rm v.p.}\sum_{n\in\Z}\Big({1\/|\dot\vp_2(1,\t_n) \vp_1(1,\t_n)|} +{1\/|\dot\vp_1(1,\m_n)\vp_2(1,\m_n)|}-2\Big),
\end{aligned}
\]
The product rule therefore identifies the two denominators in the second line of \er{trace-tm} with \(|\dot\gD_1(\tau_n)|\) and \(|\gD_1(\mu_n)|\), respectively. This proves the first identity in \er{trace-2map}.
Similarly, the trace identities for the spectra \(\n\) and \(\vr\) gives a second representation of \(v_2(0)\):
$$
\begin{aligned}
v_2(0)&={1\/2}{\rm v.p.}\sum_{n\in\Z}\Big(1-{e^{\gs_n}\/ |\dot\vt_2(1,\n_n)|}+1-{e^{\gu_n}\/|\dot\vt_1(1,\vr_n)|}\Big) \\
&={1\/2}{\rm v.p.}\sum_{n\in\Z} \Big(1-{1\/|\dot\gD_2(\eta_n)|}\Big),
\end{aligned}
$$
where $\e=(\e_n)_{n\in\Z}=\vr\star\n$ and $\gD_2(\cdot)=\vt_1(1,\cdot) \vt_2(1,\cdot)$.
Then \er{trace-2map} follows.              \BBox

\begin{lemma}
Define the function
\[
\lb{def-R}
R(\l)={\vp_1(1,\l)\/\vp_1^o(1,\l)}.
\]
Then
\[
\lb{limit}
\lim_{t\to+\iy}\Im\big(t\cdot\ln R(it)\big) ={\rm v.p.}\sum_{n\in\Z}\d_n,
\]
where \(\ln\) denotes the principal logarithm and the principal value is taken over symmetric partial sums.
\end{lemma}

\no {\bf Proof.} The functions $\vp_1(1,\l)$ and $\vp_1^o(1,\l)$ are entire and have the following Hadamard factorizations:
$$
\vp_1(1,\l)=(\m_0-\l) \ {\rm v.p.}\prod_{\substack{n\in\Z \\ n\neq 0}} \frac{\m_n-\l}{\m_n^o}, \qqq
\vp_1^0(1,\l)=(-\l) \ {\rm v.p.}\prod_{\substack{n\in\Z\\n\neq 0}} \frac{\m_n^o-\l}{\m_n^o}.
$$
Let $\m_n-\m_n^o=\d_n$. Suppose that $\d_0=\m_0$ and
$$
\d_n={A\/2\m_n^o}+r_n, \qq n\neq0, \qqq A=(\|v\|^2+v_2^-), \qqq r=(r_n)_{n\neq0}\in\ell^1.
$$
Taking the quotient and incorporating the \(n=0\) factor into the product gives
\[
\lb{quotient}
\begin{aligned}
\frac{\vp_1(1,\l)}{\vp_1^0(1,\l)}
&={\rm v.p.}\prod_{n\in\Z}\frac{\mu_n-\l}{\m_n^o-\l}
={\rm v.p.}\prod_{n\in\Z}\left(1-\frac{\mu_n-\m_n^o}{\l-\m_n^o}\right)
={\rm v.p.}\prod_{n\in\Z}\left(1-\frac{\d_n}{\l-\m_n^o}\right).
\end{aligned}
\]
The assumed decomposition implies that $(\d_n)\in\ell^2$.
Let $z_n(t)=\delta_n/(it-\m_n^o)$ for $t>0$.
Then $|z_n(t)|<1/2$ for all sufficiently large $t$.
By the Cauchy-Schwarz inequality and the estimate $\sum_n(t^2+(\m_n^o)^2)^{-1}=O(t^{-1})$,
$$
\sum_{n\in\Z}|z_n(t)|=O(|t|^{-{1\/2}}), \qqq \text{and} \qqq \sum_{n\in\Z}|z_n(t)|^2=O(|t|^{-2}).
$$
The bound $|\ln(1-z)|\le 2|z|$ for $|z|\le {1\/2}$ shows that $L(t)=\sum_n\ln(1-z_n(t))$ converges absolutely for sufficiently large $t$ and tends to zero as $t\to+\iy$.
By \er{quotient}, $e^{L(t)}=R(it)$. Since $|\Im L(t)|<\pi$ for all sufficiently large $t$, we have $L(t)=\ln R(it)$.
The uniform expansion $\ln (1-z)=-z+O(|z|^2)$ for $|z|\le {1\/2}$ therefore yields
$$
\ln R(it)
={\rm v.p.}\sum_{n\in\Z}\ln\Big(1-\frac{\d_n}{it-\m_n^o}\Big)
=-{\rm v.p.}\sum_{n\in\Z}\frac{\d_n}{it-\m_n^o}+O(|t|^{-2}).
$$
Multiplying by \(t\) and taking imaginary parts, we obtain
$$
\Im\Big(t\cdot\ln R(it)\Big)=\d_0+\sum_{n\neq0}\Big({A\/2\m_n^o}+r_n\Big){t^2\/ t^2+(\m_n^o)^2}+O(|t|^{-1}).
$$
Since the weight \(t^2/(t^2+(\m_n^o)^2)\) is even in \(n\) and tends to \(1\) for each fixed \(n\),
the terms involving \(A/2\m_n^o\) cancel in pairs because \(\m_{-n}^o=-\m_n^o\).
By dominated convergence, the remaining terms tend to \(\d_0+\sum_{n\ne0}r_n\), which equals \({\rm v.p.}\sum_{n\in\Z}\d_n\) in view of the same pairwise cancellation. Then \er{limit} follows.            \BBox

\no {\bf Proof of Theorem \ref{T-trace}.}
Let $v\in\mH$ and $R(\l)$ defined in \er{def-R}. Evaluating the asymptotics of the fundamental solutions in \er{asym-Funds} and \er{ass4} at \(\l=it\), we obtain, as \(t\to+\infty\),
\[
\lb{ee2}
\ln R(it)={A\/2t}-{i v_1^+\/2t}+o(|t|^{-{3\/2}}).
\]
where $A=(\|v\|^2+v_2^-)$.
Multiplying \er{ee2} by $t$, taking imaginary parts, and applying \er{limit}, we obtain the Dirichlet trace identity
\[
\lb{trace-1}
{\rm v.p.}\sum_{n\in\Z}\big(\m_n(v)-\m_n^o\big) =-{1\/2}\big(v_1(1)+v_1(0)\big).
\]
Let $p=\1_-v$. By \er{iso-n&vr}, the components of $\m$ and $\n$ satisfy \(\n_n(p)=\m_n(-p)\).
Identity \er{trace-1} implies that
$$
{\rm v.p.}\sum_{n\in\Z}(\n_n(p)-\n_n^o)={\rm v.p.}\sum_{n\in\Z}(\m_n(\1_-p)-\m_n^o) ={1\/2}\big(p_1(1)+p_1(0)\big),
$$
Let $u=\gF v$.
By Theorem \ref{T-shiftmap}, the mappings $\t$ and $\m$ are isomorphic, as are $\vr$ and $\n$.
Their components satisfy \er{iso-m&t}. Applying the corresponding trace formulas at \(\gF^*u\), we obtain
$$
{\rm v.p.}\sum_{n\in\Z}(\t_n(u)-\t_n^o)={\rm v.p.}\sum_{n\in\Z}(\m_n(\gF^*u)-\m_n^o) ={1\/2}\big(u_1(1)-u_1(0)\big),
$$
$$
{\rm v.p.}\sum_{n\in\Z}(\vr_n(u)-\vr_n^o)={\rm v.p.}\sum_{n\in\Z}(\n_n(\gF^*u)-\n_n^o) =-{1\/2}\big(u_1(1)-u_1(0)\big).
$$
These prove \er{trace1}.
The potential space is invariant under \(J\), so (1.25) also applies to \(v^*=Jv=(v_2,-v_1)\).
Substituting \((v^*)_1=v_2\) into the right-hand sides of the four identities in \er{trace1} gives
$$
-{1\/2}\big(v_2(1)+v_2(0)\big)={\rm v.p.}\sum_{n\in\Z}\big(\m_n(v^*)-\m_n^o\big)=-{\rm v.p.}\sum_{n\in\Z}\big(\n_n(v^*)-\n_n^o\big)  .
$$
and
$$
{1\/2}\big(v_2(1)-v_2(0)\big)={\rm v.p.}\sum_{n\in\Z}\big(\t_n(v^*)-\t_n^o\big)=-{\rm v.p.}\sum_{n\in\Z}\big(\vr_n(v^*)-\vr_n^o\big),
$$
These prove \er{trace2}.           \BBox

\no  {\bf Proof of Corollary \ref{C-4maptrace}.} Recall that the four-spectral mapping $\gf=(\gf_n)_{n\in\Z}$ is given by \er{4-map}.
By the direct computation of identity \er{trace1}, we obtain
$$
\begin{aligned}
v_1(1)+v_1(0)={\rm v.p.}\sum_{n\in\Z}\big(\n_n(p)-\n_n^o\big) -{\rm v.p.}\sum_{n\in\Z}\big(\m_n(p)-\m_n^o\big)
=2\cdot{\rm v.p.}\sum_{n\in\Z}\gf_{2n},
\end{aligned}
$$
and
$$
\begin{aligned}
v_1(1)-v_1(0)={\rm v.p.}\sum_{n\in\Z}\big(\t_n(p)-\t_n^o\big) -{\rm v.p.}\sum_{n\in\Z}\big(\vr_n(p)-\vr_n^o\big)
=-2\cdot{\rm v.p.}\sum_{n\in\Z}\gf_{2n-1},
\end{aligned}
$$
which yields identities \er{trace-4map}.

\setlength{\itemsep}{-\parskip} \footnotesize \no  {\bf
Acknowledgments.}  The research of E. K.  was supported by Saint-Petersburg State University for a research project 161726127.


\begin{thebibliography} {9999}\setlength{\itemsep}{-\parskip}
\footnotesize \footnotesize

\bibitem {A67} \`E. Abdukadyrov, Computation of the regularized trace for a Dirac system, Vestnik Moskov. Univ. Ser. I Mat. Meh.  22 (1967), no.~4, 17--24.


\bibitem {B46} G. Borg, Eine Umkehrung der Sturm-Liouvilleschen Eigenwertaufgabe, Bestimmung der Differentialgleichung durch  die Eigenwerte, Acta Math. 78 (1946), 1--96.

\bibitem {BK13} A. Badanin and E.~L. Korotyaev, Trace formula for fourth order operators on the circle, Dyn. Partial Differ. Equ. {10} (2013), no.~4, 343--352.

\bibitem {BK15} A. Badanin and E.~L. Korotyaev, Trace formulas for fourth order operators on unit interval, II, Dyn. Partial Differ. Equ. {12} (2015), no.~3, 217--239.


\bibitem {CG02} S. L. Clark and F. Gesztesy, Weyl-Titchmarsh $M$-function asymptotics, local uniqueness results, trace formulas, and Borg-type theorems for Dirac operators, Trans. Amer. Math. Soc. 354 (2002), no.~9, 3475--3534.


\bibitem {DT84} B.~E.~J. Dahlberg and E. Trubowitz, The inverse Sturm-Liouville problem. III, Comm. Pure Appl. Math. {37} (1984), no.~2, 255--267.

\bibitem {DK00} V. B. Daskalov and E. Kh. Khristov, Explicit Formulae for the Inverse Problem for the Regular Dirac Operator, Inverse Problems 16 (1)(2000), 247--258.

\bibitem {D58} L.~A. Dickey, Trace formulas for Sturm-Liouville differential operators, Uspehi Mat. Nauk (N.S.) 13(1958), no.~3(81), 111--143.

\bibitem {D75} B. A. Dubrovin, Periodic problems for the Korteveg de Vries equation in the class of  finite-gap potentials, Funct. Anal. Appl. 9(1975), 215--223.



\bibitem {GL53} I.~M. Gel'fand and B.~M. Levitan, On a simple identity for the characteristic values of a differential operator of the second order, Doklady Akad. Nauk SSSR (N.S.) {88} (1953), 593--596.


\bibitem{GG93} B. Gr\'ebert and J.-C. Guillot, Gaps of one-dimensional periodic AKNS systems, Forum Math. 5 (1993), no.~5, 459--504.

\bibitem{G05} N.~J. Guliyev, The regularized trace formula for the Sturm-Liouville equation with spectral parameter in the boundary conditions, Proc. Inst. Math. Mech. Natl. Acad. Sci. Azerb. 22(2005), 99--102.


\bibitem {IMT84} E.~L. Isaacson, H.~P. McKean Jr. and E. Trubowitz, The inverse Sturm-Liouville problem. II, Comm. Pure Appl. Math. {37} (1984), no.~1, 1--11.

\bibitem {IM75} A. R. Its and V. B. Matveev, Schr\"odinger operators with the finite-band spectrum and the N-soliton solutions of the Korteweg-de Vries equation. (Russian) Teoret. Mat. Fiz. 23(1975), no. 1, 51--68.

\bibitem {JL97}  M. Jodeit and B. M. Levitan, The isospectrality problem for the classical Sturm-Liouville equation. Adv. Differential Equations {2}(1997), 297--318.

\bibitem {KST18} T. Kappeler, B. Schaad and P.~J. Topalov, Asymptotics of spectral quantities of Zakharov-Shabat operators, J. Differential Equations {265} (2018), no.~11, 5604--5653.

\bibitem {KK95} P. Kargaev and E.~L. Korotyaev, Effective masses and conformal mappings, Comm. Math. Phys. 169 (1995), no.~3, 597--625.

\bibitem {K26} E.~L. Korotyaev, Isomorphic inverse impedance problems, in preparation.

\bibitem {K25} E.~L. Korotyaev, Isomorphic inverse problems, Russian Journal of Mathematical Physics, 32(2025), No. 2, 314--340.

\bibitem {K97m}  E. Korotyaev, The estimates of periodic potentials in terms of effective masses. Comm. Math. Phys. 183 (1997), no. 2, 383--400.

\bibitem {K19} E.~L. Korotyaev, Inverse Sturm-Liouville problems for non-Borg conditions, Journal of Inverse and Ill-Posed Problems, 27(2019), no 3. 445--452.

\bibitem {K08} E.~L. Korotyaev, Spectral estimates for  matrix-valued periodic Dirac operators, Asymptot. Anal. {59} (2008), no.~3-4,  195--225.

\bibitem{K06} E.~L. Korotyaev, Estimates for the Hill operator. II. J. Differential Equations 223 (2006), no. 2, 229--260.

\bibitem{K05} E.~L. Korotyaev, Inverse problem and estimates for periodic Zakharov-Shabat systems, J. Reine Angew. Math. 583(2005), 87--115.

\bibitem {K01} E.~L. Korotyaev, Marchenko-Ostrovki mapping for periodic Zakharov-Shabat systems, J. Differential Equations, 175(2001), no.2, 244--274.

\bibitem {K98} E.~L. Korotyaev, Estimates of periodic potentials in terms of gap lengths, Comm. Math. Phys. 197 (1998), no.~3, 521--526.

\bibitem {K97} E.~L. Korotyaev, The inverse problem for the Hill operator. I, Internat. Math. Res. Notices {1997}, no.~3, 113--125.

\bibitem {K96}  Korotyaev, E. Metric properties of conformal mappings on the complex plane with parallel slits. Int. Math. Res. Not. 1996, no. 10, 493--503.

\bibitem {KC09} E.~L. Korotyaev and D. Chelkak, The inverse Sturm-Liouville problem with mixed boundary conditions. St. Petersburg Math. J. {21} (2010), no.~5, 761--778.

\bibitem {KM22} E.~L. Korotyaev and D. Mokeev, Dubrovin equation for periodic Dirac operator on the half-line. Appl. Anal. 101 (2022), no. 1, 337--365.

\bibitem {KZ26} E.~L. Korotyaev and Z. Zhang, Inverse problems for Zakharov--Shabat operators  and their isomorphisms, J. Differential Equations. 489(2027), paper No. 114862.


\bibitem {L49} N. Levinson, The inverse Sturm-Liouville problem, Mat. Tidsskr. B {1949}(1949), 25--30

\bibitem {L64} B.~M. Levitan, Calculation of the regularized trace for the Sturm-Liouville operator, Uspehi Mat. Nauk 19(1964), no.~1(115), 161--165.

\bibitem{LS91} B.~M. Levitan and I.~S. Sargsyan, Sturm-Liouville and Dirac operators, translated from the Russian, Mathematics and its Applications (Soviet Series), 59, Kluwer Acad. Publ., Dordrecht, 1991.

\bibitem {MO75} V.~A. Marchenko and I.~V. Ostrovski\u i. A characterization of the spectrum  of the Hill operator, Mat. Sb. (N.S.). 97(139) (1975), no.~4(8), 540--606, 633--634.

\bibitem{Pi02} V. U. Pierce, Determining the potential of a Sturm-Liouville operator from its Dirichlet and Neumann spectra. Pacific J. Math. 204 (2002), 497--509.

\bibitem{PT87} J. P\"oschel and E. Trubowitz, Inverse spectral theory,  Pure and Applied Mathematics, 130, Academic Press, Boston, MA, 1987.

\bibitem{R21} L. Rzepnicki, Asymptotic behavior of solutions of the Dirac system with an integrable potential, Integral Equations Operator Theory {93} (2021), no.~5, Paper No. 55, 24 pp.

\bibitem{S67} V.~A. Sadovnichi\u i, On identities for the eigenvalues of a Dirac system and other systems of higher order, Vestnik Moskov. Univ. Ser. I Mat. Meh. 22(1967), no.~3, 37--47.


\bibitem{S15} A.~O. Shcherbakov, Regularized trace of the Dirac operator, Math. Notes 98(2015), no.~1-2, 168--179; translated from Mat. Zametki 98(2015), no.~1, 134--146.

\bibitem{Th92} B. Thaller, The Dirac Equation, Texts and Monographs in Physics, Springer-Verlag, Berlin, 1992.

\bibitem{Tr77} E. Trubowitz, The inverse problem for periodic potentials, Commun. Pure Appl. Math. 30 (3) (1977), 321--337.



\end{thebibliography}
\end{document}